\documentclass[11pt]{article}
\usepackage[margin=1in]{geometry}
\usepackage{amsmath,amssymb,amsthm}
\usepackage{cmap}\usepackage{lmodern}
\usepackage[colorlinks=true,linkcolor=blue,citecolor=blue,urlcolor=blue]{hyperref}
\newtheorem{theorem}{Theorem}[section]
\newtheorem{proposition}[theorem]{Proposition}
\newtheorem{lemma}[theorem]{Lemma}
\newtheorem{corollary}[theorem]{Corollary}
\theoremstyle{definition}\newtheorem{definition}[theorem]{Definition}
\theoremstyle{remark}\newtheorem{remark}[theorem]{Remark}

\title{Infinitely many drops in the mediation number}
\author{Lijie Yang\\ Shenzhen University, Shenzhen, China\\ Email: 2610140009@mails.szu.edu.cn}
\date{December 14, 2026}
\begin{document}
\maketitle
\begin{abstract}
For every prime $p$ and integer $t\ge 1$, with $q=p^{2t}$,
\[
\mu(p^{4t}+p^{2t})=p^{2t}+1>p^{2t}=\mu(p^{4t}+p^{2t}+1);
\]
in particular $\mu(20)=5>4=\mu(21)$ and $\mu(90)=10>9=\mu(91)$.
Thus the mediation number $\mu(n)$ is not nondecreasing, answering
Problem~6.4 of Gutin et al.\ (2005) in the negative, with infinitely
many drops of exactly one. More generally, if a projective plane of
order $q\ge2$ exists and $\Delta(q)$---equal to $q+1$ for
$q\equiv0,3\pmod4$ and to $q-1$ for $q\equiv1,2\pmod4$---is not a
square, then $\mu(q^2+q)=q+1$ and $\mu(q^2+q+1)=q$. The lower bound
uses the classical Bose--Connor determinant obstruction for pair
coverings; neither that obstruction nor the known values
$\mu(21)=4$, $\mu(20)\le5$ and $C(20,5,2)=21$ is claimed as new.
To the best of our knowledge, what is new is the connection of the criterion to $\mu$, including
the equivalence $\mu(q(q+1))=q\iff C(q(q+1),q+1,2)=q(q+1)$, the
deletion-and-repair upper-bound construction valid for every
projective-plane order, and the resulting exact drops at all
square prime powers $q=p^{2t}$.

\end{abstract}

\section{Introduction}
A digraph is \emph{mediated} if every two distinct vertices are joined
by an arc in at least one direction or have a common out-neighbour.
The \emph{mediation number} $\mu(n)$ is the minimum possible maximum
in-degree of a mediated digraph on $n$ vertices. Gutin, Jones,
Rafiey, Severini and Yeo introduced these notions in 2005
\cite[pp.~41--42]{GutinEtAl} and asked \cite[Problem~6.4, pp.~42, 50]{GutinEtAl}:
``Is $\mu(n)\le\mu(n+1)$ for each $n$?'' We answer in the negative,
with infinitely many strict drops of size one.

\subsection{Literature review}
The 2005 paper traces the underlying concept to the ``totally paired
graphs'' of Jones--Linden--Massar \cite[reference~{[11]}, p.~43]{GutinEtAl};
the parameter $\mu(n)$ and the monotonicity problem originate there.
Its counting bound \cite[Proposition~3.1, p.~44]{GutinEtAl},
$\mu(n)\ge f(n):=\lceil(\sqrt{4n-3}-1)/2\rceil$, gives
$f(20)=f(21)=4$ and so cannot separate the first counterexample.
The bridge to covering theory is the family correspondence
\cite[Proposition~4.1, p.~45]{GutinEtAl}: $\mu(n)\le d$ iff $n$ blocks
on $n$ points, each of size at most $d+1$, cover every pair and admit
a system of distinct representatives (SDR); the blocks are the closed
in-neighbourhoods. Our lower bound uses only the covering property,
whereas our constructions also preserve the SDR.

Projective planes already give the known values on one side of each
drop: planes exist at prime-power orders
\cite[Theorem~4.2, p.~46]{GutinEtAl}, and
$\mu(q^2+q+1)=q$ for prime powers $q$
\cite[Corollary~4.5, p.~46]{GutinEtAl}; in particular $\mu(21)=4$ is
an existing result, as is $\mu(20)\le5$
\cite[Proposition~5.6, p.~48]{GutinEtAl}. More generally
\cite[Theorem~5.1, pp.~46--47]{GutinEtAl} yields
$\mu(q^2+q)\le q+1$ when $q-1$ is a prime power (e.g.\ $q=4,9$), but
not, for instance, when $q=p^{2t}$ with $p$ odd and $t\ge2$, nor for
$q=4^t$, $t\ge2$. Section~4 proves this upper bound for \emph{every}
projective-plane order $q$, with no condition on $\Delta(q)$.

The lower-bound obstruction is classical covering theory. Write
$C(v,k,2)$ for the minimum number of $k$-subsets of a $v$-set covering
every pair at least once (the final $2$ is the pair size). The
determinant condition for symmetric pair coverings with $1$-regular
excess is due to Bose--Connor \cite{BoseConnor}, as recorded by
Franceti\'c, Herke and Horsley \cite{FranceticEtAl}, as an adaptation
of the Bruck--Ryser--Chowla method. In particular $C(20,5,2)=21$ is
known, and by Proposition~\ref{prop:equiv} below it is equivalent to
$\mu(20)\ge5$ given $\mu(20)\le5$; neither is new here. To the best
of our knowledge Problem~6.4 had no published answer; the known
bounds left exactly the lower bound $\mu(20)\ge5$ missing. The
separate question whether $\mu(n)\le f(n)+c$ for some constant $c$
\cite[Conjecture~5.5, p.~48]{GutinEtAl} is not resolved here: at our
drops $\mu$ equals $f(n)$ or $f(n)+1$.

\subsection{Contributions}
Let a projective plane of order $q\ge2$ exist and let $\Delta(q)$ be
as in the abstract. If $\Delta(q)$ is not a square, Theorem~\ref{thm:main}
gives $\mu(q^2+q)=q+1$ and $\mu(q^2+q+1)=q$. For every square prime
power $q=p^{2t}$ ($p$ prime, $t\ge1$) the plane exists and
$\Delta(q)$ is automatically a nonsquare, whence
\begin{equation}\label{eq:drops}
\mu(p^{4t}+p^{2t})=p^{2t}+1>p^{2t}=\mu(p^{4t}+p^{2t}+1),
\end{equation}
including $q=4$ ($\mu(20)=5>4=\mu(21)$), $q=9$
($\mu(90)=10>9=\mu(91)$) and $q=16,25,\dots$; the earlier family
$q=4^t$ is the case $p=2$. When $\Delta(q)$ is a square (e.g.\
$q=3,5,8$) the criterion makes no assertion.

The proof has three parts. First (Proposition~\ref{prop:equiv}), on
the line $n=q(q+1)$ the mediation number attains its counting lower
bound $q$ iff the covering number $C(n,q+1,2)$ attains $n$: there,
the SDR condition comes for free. Second (Section~3), if
$\mu(q^2+q)\le q$ a tight incidence count forces a symmetric covering
whose excess is a perfect matching, and the classical determinant
argument forces $\Delta(q)$ to be a square; the contrapositive is
the lower bound. Third (Section~4), deleting a matched point and
line from a projective plane and repairing the uncovered pairs on
the deleted line, enlarging distinct remaining blocks while retaining
an SDR, gives the matching upper bound. We do not claim as new the
counting bound, the family correspondence, $\mu(21)=4$,
$\mu(20)\le5$, $C(20,5,2)=21$, or the determinant obstruction itself.
The novelty claimed is the connection of the criterion to $\mu$
(including Proposition~\ref{prop:equiv}), the upper-bound
construction for every plane order, and the exact drops
\eqref{eq:drops} at all square prime powers.

\section{Definitions and preliminaries}
\begin{definition}[\cite{GutinEtAl}, pp.~41--42]
A finite digraph $D=(V,A)$ is \emph{mediated} if for every distinct
$x,y\in V$, $xy\in A$, $yx\in A$, or some $z$ has $xz,yz\in A$.
With $N^-(z)=\{x:xz\in A\}$ and $N^-[z]=\{z\}\cup N^-(z)$,
$\mu(n)=\min\{\max_z|N^-(z)|: D\text{ mediated},\,|V|=n\}$.
Loops are never needed and are assumed absent.
\end{definition}
\begin{definition}
A \emph{mediated family} on an $n$-point set $X$ is an indexed family
$\mathcal B=(B_i)_{i=1}^n$, $B_i\subseteq X$ (repeats allowed), such
that every pair of distinct points lies in some $B_i$ and $\mathcal B$
has an SDR: distinct representatives $r_i\in B_i$.
For $q\ge2$ set
$\Delta(q)=q+1$ if $q\equiv0,3\pmod4$ and $\Delta(q)=q-1$ if
$q\equiv1,2\pmod4$.
\end{definition}
\begin{lemma}[\cite{GutinEtAl}, Proposition~4.1, p.~45]\label{lem:family}
$\mu(n)\le d$ iff there is a mediated family on $n$ points with all
blocks of size at most $d+1$.
\end{lemma}
\begin{proof}
If $D$ is mediated with maximum in-degree at most $d$, the blocks
$B_z=N^-[z]$ cover every pair (a pair $\{x,y\}$ lies in $B_y$, $B_x$,
or $B_z$ for a common out-neighbour $z$), have size at most $d+1$,
and $z\in B_z$ is an SDR. Conversely, given such a family with SDR
$(r_i)$, relabel blocks by their representatives as $B_z$, $z\in X$,
and take arcs $xz$ for $x\in B_z\setminus\{z\}$. A pair in $B_z$ then
has an arc one way if $z$ is one of the pair, and otherwise the
common out-neighbour $z$; in-degrees are $|B_z|-1\le d$.
\end{proof}
Counting pairs covered by $n$ blocks of size at most $d+1$ gives the
known bound \cite[Proposition~3.1, p.~44]{GutinEtAl}: $\mu(n)\le d$
implies $d(d+1)\ge n-1$. We use it only through the following
equivalence, which isolates where the SDR condition is automatic.
\begin{proposition}\label{prop:equiv}
For every integer $q\ge2$, with $n=q(q+1)$,
\[
\mu(n)=q\quad\Longleftrightarrow\quad C(n,q+1,2)=n.
\]
\end{proposition}
\begin{proof}
First, any pair covering of an $n$-set by $(q+1)$-sets has at least
$n$ blocks: the blocks through a point $x$ must cover the other
$n-1=q(q+1)-1$ points, each covering at most $q$ of them, so $x$
lies in at least $q+1$ blocks; summing over $x$, $b$ blocks give
$b(q+1)\ge n(q+1)$. Hence $C(n,q+1,2)\ge n$. Also $\mu(n)\ge q$,
since $d\le q-1$ gives $d(d+1)\le q(q-1)<n-1$.

If $\mu(n)=q$, Lemma~\ref{lem:family} gives $n$ blocks of size at
most $q+1$ covering all pairs; enlarging them to $(q+1)$-sets shows
$C(n,q+1,2)\le n$, hence equality. Conversely, if $C(n,q+1,2)=n$,
take $n$ covering $(q+1)$-sets. By the count above every point lies
in at least $q+1$ blocks, and the total incidence count is exactly
$n(q+1)$, so every point lies in exactly $q+1$ blocks: the incidence
bipartite graph is $(q+1)$-regular, hence has a perfect matching
(Hall's theorem), i.e.\ an SDR. Lemma~\ref{lem:family} gives
$\mu(n)\le q$, and with $\mu(n)\ge q$ equality holds.
\end{proof}
For $q=4$ this says $\mu(20)=4\iff C(20,5,2)=20$; since the classical
value is $C(20,5,2)=21$ and $\mu(20)\le5$ is known, $\mu(20)=5$. The
next section reproves the needed obstruction self-containedly for
general $q$, in the form used below.

\section{The lower bound}
The determinant obstruction used here is classical
\cite{BoseConnor,FranceticEtAl}; we give a self-contained proof for
pair coverings and claim only its application to $\mu$.
\begin{proposition}\label{prop:lower}
Let $q\ge2$. If $\Delta(q)$ is not a square, then
$\mu(q^2+q)\ge q+1$ (equivalently, by Proposition~\ref{prop:equiv}
and $\mu(q(q+1))\ge q$, $C(q(q+1),q+1,2)\ge q(q+1)+1$).
\end{proposition}
\begin{proof}
Suppose $\mu(n)\le q$ for $n=q(q+1)$. By Lemma~\ref{lem:family},
$n$ blocks $B_1,\dots,B_n$ of size at most $q+1$ cover all pairs.
For $x$ in the point set $X$ let $r_x$ be the number of blocks
containing $x$ (with multiplicity). These blocks cover the $n-1$
other points, at most $q$ each, so $qr_x\ge n-1=q(q+1)-1>q^2$ and
$r_x\ge q+1$. Counting incidences,
$n(q+1)\le\sum_x r_x=\sum_i|B_i|\le n(q+1)$; hence
$r_x=q+1$ for all $x$ and $|B_i|=q+1$ for all $i$.

Let $\lambda_{xy}$ be the number of blocks containing distinct
$x,y$; $\lambda_{xy}\ge1$. For fixed $x$,
$\sum_{y\ne x}\lambda_{xy}=\sum_{i\ni x}(|B_i|-1)=(q+1)q=n$, so
$\sum_{y\ne x}(\lambda_{xy}-1)=1$: each $x$ has a unique partner $y$
with $\lambda_{xy}=2$, and $\lambda_{xz}=1$ otherwise. These pairs
form a perfect matching on $X$; let $P$ be its adjacency matrix,
$A$ the point--block incidence matrix, $I,J$ the identity and
all-ones matrices. Reading off diagonal and off-diagonal entries,
\begin{equation}\label{eq:AAT}
AA^{\mathsf T}=qI+J+P.
\end{equation}
Write $m=n/2=q(q+1)/2$. On $\operatorname{span}\{\mathbf 1\}$,
$qI+J+P$ acts as $q+n+1=(q+1)^2$; on the $(m-1)$-dimensional space
of vectors constant on matched pairs with coordinate sum $0$ it acts
as $q+1$ (there $J=0$, $P=1$); on the $m$-dimensional space of
vectors antisymmetric on each pair it acts as $q-1$ (there $J=0$,
$P=-1$). These spaces are pairwise orthogonal and span
$\mathbb R^X$, so
\[
\det(AA^{\mathsf T})=(q+1)^{m+1}(q-1)^m=\det(A)^2,
\]
a perfect square. Hence for every prime $\ell$,
$(m+1)v_\ell(q+1)+mv_\ell(q-1)$ is even. If $m$ is even, $q+1$ is a
square; if $m$ is odd, $q-1$ is a square. Since
$m=q(q+1)/2$ is even exactly for $q\equiv0,3\pmod4$, in either case
$\Delta(q)$ is a square---contrary to hypothesis.
\end{proof}

\section{The upper bounds}
For prime-power $q$, $\mu(q^2+q+1)=q$ is
\cite[Corollary~4.5, p.~46]{GutinEtAl} (in particular $\mu(21)=4$);
the proof below uses only existence of the plane, and the second
bound---for every plane order---is the construction contributed here.
\begin{proposition}\label{prop:upper}
If a projective plane of order $q$ exists, then
$\mu(q^2+q+1)=q$ and $\mu(q^2+q)\le q+1$.
\end{proposition}
\begin{proof}
Let $X,\mathcal L$ be the points and lines; $|X|=|\mathcal L|=
q^2+q+1$, each line has $q+1$ points, each point lies on $q+1$ lines,
and two distinct points determine a unique line. In the incidence
bipartite graph, any $\mathcal A\subseteq\mathcal L$ has neighbour
set $N(\mathcal A)$ with $(q+1)|\mathcal A|\le(q+1)|N(\mathcal A)|$,
so Hall's theorem gives a perfect matching: a bijection
$r:\mathcal L\to X$ with $r(M)\in M$. The lines thus form a mediated
family with blocks of size $q+1$, so $\mu(q^2+q+1)\le q$ by
Lemma~\ref{lem:family}; the counting bound $d(d+1)\ge q(q+1)$ forces
$d\ge q$, proving equality.

For the second bound, fix $L\in\mathcal L$, put $p=r(L)$,
$X_0=X\setminus\{p\}$, $\mathcal L_0=\mathcal L\setminus\{L\}$,
$S=L\setminus\{p\}$, and initial blocks $B_M=M\setminus\{p\}$ for
$M\in\mathcal L_0$. There are $q^2+q$ points and blocks, and
$r(M)\ne p$ for $M\ne L$, so $r$ restricts to an SDR. Pairs not
contained in $S$ are already covered: their unique line is not $L$
and survives deletion of $p$. It remains to repair the pairs inside
$S$ (the pairs whose unique line was $L$).

For each two-element $E\subseteq S$ choose an endpoint $x(E)\in E$,
the other being $y(E)$. For $x\in S$ let
$\mathcal E_x=\{E:x(E)=x\}$ and $\mathcal C_x=\{M\in\mathcal L_0:
x\in M\}$. Then $|\mathcal E_x|\le q-1$ (there are $q-1$ other points
of $S$) while $|\mathcal C_x|=q$ ($x$ lies on $q+1$ lines, one of
which is $L$), so choose an injection $f_x:\mathcal E_x\to\mathcal C_x$
and set $M_E=f_{x(E)}(E)$. The lines $M_E$ are distinct for distinct
$E$: within one $\mathcal E_x$ by injectivity of $f_x$, and across
$x\ne x'$ because $\mathcal C_x\cap\mathcal C_{x'}=\varnothing$ (a
common line through $x,x'$ would be $L\notin\mathcal L_0$). Define
the repaired block $C_M=B_M\cup\{y(E)\}$ if $M=M_E$ for some $E$, and
$C_M=B_M$ otherwise; this is unambiguous since the $M_E$ are
distinct, so each block is enlarged at most once.

Coverage: pairs outside $S$ were covered already and blocks only
grow; a pair $E=\{u,v\}\subseteq S$ lies in $C_{M_E}$, since
$x(E)\in M_E$ by construction and $y(E)$ was added. Sizes:
$M_E$ contains $x(E)$ but neither $y(E)$ nor $p$ (the unique line
through either pair with $x(E)$ is $L$), so $|B_{M_E}|=q+1$ and
$|C_{M_E}|=q+2$; all other blocks have size at most $q+1$. Finally
$B_M\subseteq C_M$, so $r$ remains an SDR. Thus $(C_M)$ is a mediated
family on $q^2+q$ points with blocks of size at most $q+2$, and
Lemma~\ref{lem:family} with $d=q+1$ gives $\mu(q^2+q)\le q+1$.
\end{proof}

\section{Exact drops at square prime powers}
\begin{theorem}\label{thm:main}
Let $q\ge2$ and suppose a projective plane of order $q$ exists. If
$\Delta(q)$ is not a square, then
$\mu(q^2+q)=q+1$ and $\mu(q^2+q+1)=q$: $\mu$ drops by exactly one
between these consecutive arguments.
\end{theorem}
\begin{proof}
Proposition~\ref{prop:lower} gives $\mu(q^2+q)\ge q+1$ and
Proposition~\ref{prop:upper} gives $\mu(q^2+q)\le q+1$ and
$\mu(q^2+q+1)=q$.
\end{proof}
\begin{corollary}\label{cor:square}
For every prime $p$ and integer $t\ge1$,
\[
\mu(p^{4t}+p^{2t})=p^{2t}+1>p^{2t}=\mu(p^{4t}+p^{2t}+1).
\]
Hence $\mu$ has infinitely many drops and
\cite[Problem~6.4, p.~50]{GutinEtAl} has a negative answer; in
particular $\mu(20)=5>4=\mu(21)$.
\end{corollary}
\begin{proof}
Put $q=p^{2t}$, a prime power, so a plane of order $q$ exists
\cite[Theorem~4.2, p.~46]{GutinEtAl}. If $p=2$ then $4\mid q$,
$\Delta(q)=q+1$, and $(p^t)^2=q<q+1<(p^t+1)^2=q+2p^t+1$. If $p$ is
odd then $q\equiv1\pmod4$, $\Delta(q)=q-1$, and
$(p^t-1)^2=q-2p^t+1<q-1<q=(p^t)^2$ (using $p^t\ge3$). In both cases
$\Delta(q)$ lies strictly between consecutive squares, so
Theorem~\ref{thm:main} applies with $q^2+q=p^{4t}+p^{2t}$. As
$p,t$ vary these arguments are unbounded, giving infinitely many
distinct drops; $p=2$, $t=1$ gives $\mu(20)=5>4=\mu(21)$.
\end{proof}
\begin{remark}
The criterion also applies at $q=7,11,13$ ($\Delta(q)=8,12,12$), and
gives no conclusion at $q=2,3,5,8,17$ ($\Delta(q)=1,4,4,9,16$).
Small witnesses $D=\{-3,-2,-1,0,4,7\}\subseteq\mathbb Z_{20}$ and
$D'=\{0,1,4,14,16\}\subseteq\mathbb Z_{21}$ with $D-D=\mathbb Z_{20}$,
$D'-D'=\mathbb Z_{21}$ give $\mu(20)\le5$ and $\mu(21)\le4$ directly
via translates, but both bounds were already known
\cite[Proposition~5.6, p.~48; Corollary~4.5, p.~46]{GutinEtAl}.
The accompanying \texttt{Mu.lean} is only a partial (Stage~A)
formalisation in Lean~4, with no \texttt{sorry}, covering the
definitions, the family correspondence and the small witnesses; in
particular the determinant lower bound $\mu(20)\ge5$,
Proposition~\ref{prop:equiv} and Corollary~\ref{cor:square} are
\emph{not} formalised, and no claim of full formalisation is made.
\end{remark}

\paragraph{Declaration on the use of AI tools.}
AI tools assisted with literature search, computation, and drafting;
the author verified all claims and takes full responsibility.

\end{document}